\documentclass[11pt,reqno,a4paper]{amsart}
\usepackage[T1]{fontenc}
\usepackage{lmodern}
\usepackage[textwidth=148mm,textheight=229mm,centering]{geometry}
\usepackage{amsmath,amssymb,amsthm,mathrsfs,mathtools,booktabs}
\usepackage{enumitem}
\PassOptionsToPackage{hyphens}{url}
\usepackage[hidelinks]{hyperref}
\usepackage[expansion=false]{microtype}
\setlist{nosep}
\numberwithin{equation}{section}
\newtheorem{theorem}{Theorem}[section]
\newtheorem{proposition}[theorem]{Proposition}
\newtheorem{lemma}[theorem]{Lemma}
\newtheorem{corollary}[theorem]{Corollary}
\theoremstyle{definition}
\newcommand{\R}{\mathbb R}

\newcommand{\Id}{\operatorname{Id}}
\newcommand{\tr}{\operatorname{tr}}
\newcommand{\Ric}{\operatorname{Ric}}
\newcommand{\Spin}{\operatorname{Spin}}
\newcommand{\Sym}{\operatorname{Sym}}

\newcommand{\grad}{\operatorname{grad}}
\newcommand{\bDelta}{\overline\Delta}
\newcommand{\bg}{\overline g}
\newcommand{\inner}[2]{\langle #1,#2\rangle}

\title[Hamiltonian stability of Gauss images]{Hamiltonian stability and rigidity of Gauss images of inhomogeneous isoparametric hypersurfaces}
\author[H. Ma]{Hui Ma}
\address{Department of Mathematical Sciences, Tsinghua University,
Beijing 100084, China}
\email{ma-h@tsinghua.edu.cn}

\author[Y. Ohnita]{Yoshihiro Ohnita}
\address{Global Center for Science and Engineering, Faculty of Science
and Engineering, Waseda University, Tokyo, Japan, and Osaka Central
Advanced Mathematical Institute, Osaka Metropolitan University,
Osaka, Japan}
\email{yohnita@aoni.waseda.jp}

\author[L. Xiao]{Lixin Xiao}
\address{Chern Institute of Mathematics, Nankai University,
Tianjin 300071, China}
\email{lixinxiao@nankai.edu.cn}

\author[W. Yan]{\\Wenjiao Yan}
\address{School of Mathematical Sciences, Beijing Normal University,
Beijing 100875, China}
\email{wjyan@bnu.edu.cn}

\author[R. Zhang]{Ranyi Zhang}
\address{Department of Mathematical Sciences, Tsinghua University,
Beijing 100084, China}
\email{zhangran20@mails.tsinghua.edu.cn}

\author[W. Zhang]{Wenjin Zhang}
\address{Chern Institute of Mathematics, Nankai University,
Tianjin 300071, China}
\email{wjzhang@nankai.edu.cn}

\thanks{This work was partially supported by the National Natural Science
Foundation of China (grant nos.~12271038, 12526205, 12471048 and W2521103).}
\hypersetup{pdftitle={Hamiltonian stability and rigidity of Gauss images of inhomogeneous isoparametric hypersurfaces},
 pdfauthor={Hui Ma, Yoshihiro Ohnita, Lixin Xiao, Wenjiao Yan, Ranyi Zhang, Wenjin Zhang},
 pdfsubject={Minimal Lagrangian submanifolds of complex quadrics},
 pdfkeywords={Hamiltonian stability, isoparametric hypersurfaces, Laplace spectrum}}

\newcommand{\W}{\mathcal W}
\newcommand{\V}{\mathcal V}
\newcommand{\Res}{\mathcal R}
\newcommand{\Act}{\mathcal C}
\newcommand{\Op}{\mathcal L}
\newcommand{\AAp}{\mathcal A}
\newcommand{\YY}{\mathcal Y}
\newcommand{\spn}{\operatorname{span}}
\newcommand{\pr}{\operatorname{pr}}
\newcommand{\so}{\mathfrak{so}}
\newcommand{\sym}{\operatorname{sym}}
\newcommand{\norm}[1]{\lVert#1\rVert}
\newcommand{\Pdiff}{\mathscr P}
\date{December 28, 2026}
\begin{document}
\begin{abstract}
We prove that the Gauss image $L^n$ of a compact inhomogeneous
isoparametric hypersurface in a sphere is Hamiltonian stable if
and only if the two principal curvature multiplicities differ by
at most two.
In particular, the homogeneous and inhomogeneous families with
multiplicities $\{6,9\}$ have different Hamiltonian stability properties.
For every inhomogeneous family, we compute the Hamiltonian index
and establish Hamiltonian rigidity.
The first Laplace eigenvalue above $n$ is always $n+2$.
We derive a sharp second variation inequality
for functions orthogonal to the eigenspaces with eigenvalues in
$(0,n]$ and characterize equality.
For the four stable families, we determine
the first two positive eigenspaces and their dimensions.
\end{abstract}
\maketitle

\section{Introduction and main results}\label{sec:intro}
The oriented normal geodesics of an isoparametric hypersurface in a
sphere form a minimal Lagrangian submanifold of a complex quadric.
Ma and Ohnita determined the Hamiltonian stability of these Gauss
images in the homogeneous case \cite{MO2009,MO2014,MO2015}.
When there are four distinct principal curvatures, their criterion
for Hamiltonian instability is that the multiplicities differ by
at least three, with type EIII as the sole exception.

Ohnita asked whether, for every compact embedded isoparametric
hypersurface in a sphere, the Gauss image is Hamiltonian unstable
if and only if the multiplicities differ by at least three
\cite[p.~123]{Ohnita09}. A later report recorded the EIII exception
\cite[p.~1284]{MOreport}. We resolve the inhomogeneous case,
posed separately by Ma and Ohnita
\cite[Problem following Theorem~3.5]{MO2011}.

Let $M^n\subset S^{n+1}$ be connected, compact and oriented, with
unit normal $\nu$. Its Gauss map and Gauss image are
\[
 \mathcal G(x)=x\wedge\nu(x),\qquad
 L=\mathcal G(M)\subset Q_n=\widetilde{\mathrm{Gr}}_2(\R^{n+2}).
\]
We use the Pl\"ucker metric on the oriented Grassmannian, for which
$\Ric_{Q_n}=ng_Q$. When $M$ is isoparametric, $L$ is embedded and
$\mathcal G$ is a cyclic covering of degree $g$, the number of distinct
principal curvatures \cite[\S2.2]{MO2014}. Thus a Hamiltonian potential
on $L$ lifts to a deck-invariant function on $M$ with the pullback
metric. The distinction between the image and the immersion matters
for stability \cite[p.~277]{MO2014}.

Write $\Delta$ for the nonnegative Laplacian on $L$,
$E_a=\ker(\Delta-a)$ and $\lambda_1<\lambda_2$ for the first
two \emph{distinct} positive eigenvalues. The Hamiltonian index
$\operatorname{Ind}_H$ counts the eigenvalues in $(0,n)$ with
multiplicity, and the Hamiltonian nullity is $n_H=\dim E_n$.
Indeed, an eigenfunction with eigenvalue $\lambda$ contributes
$\lambda(\lambda-n)$ times its squared $L^2$ norm to the second
variation~\eqref{eq:second}. We call $L$ Hamiltonian rigid if the
ambient Killing potentials, restricted to $L$ and normalized to
have mean zero, span $E_n$. A stable, rigid image is called
strictly Hamiltonian stable.

Every inhomogeneous family has $g=4$ and admits a presentation
of Ozeki--Takeuchi and Ferus--Karcher--M\"unzner type (OT--FKM).
We use the order $(m,m')$ specified by that presentation
(Section~\ref{sec:class}). In the inhomogeneous case $m'\ge m-1$
by Lemma~\ref{lem:list}, and we use $(3,4)$ for the family that
also admits an indefinite $(4,3)$ presentation.
There are $m+1$ symmetric
Clifford generators on $\R^{2\ell}$, where $m'=\ell-m-1$ and
$n=2(m+m')$. For $4\mid m$, the system is called definite if the
product of the generators is scalar, and indefinite otherwise.

In this model a fourfold cover of $L$ fibers over the unit sphere
in the span of the Clifford generators. The fibration induces a
Riemannian submersion from $L$ onto $\R P^m(1/\sqrt2)$.
The main difficulty is to control eigenfunctions that vary along
the fibers. We prove that every Laplace eigenfunction with
eigenvalue in $(0,n)$ is constant along the fibers and that every
Hamiltonian Jacobi field is induced by an ambient rotation.

\begin{theorem}\label{thm:summary}
Let $M^n\subset S^{n+1}$ be a connected compact oriented
inhomogeneous isoparametric hypersurface. Its Gauss image is
Hamiltonian rigid and satisfies
\begin{equation}\label{eq:first}
 \lambda_1(L)=\min\{n,4(m+1)\}.
\end{equation}
It is Hamiltonian unstable if and only if $|m-m'|\ge3$.
The stable families are exactly those in Table~\ref{tab:main}.
For $0<\lambda<n$, $E_\lambda$ is the pullback of the $\lambda$-eigenspace
on $\R P^m(1/\sqrt2)$ by the projection in Section~\ref{sec:fibre}.
In particular,
\begin{equation}\label{eq:index}
 \operatorname{Ind}_H(L)=
 \sum_{\substack{k\ge2,\ k\ \mathrm{even}\\ 2k(k+m-1)<n}}
 \left[\binom{m+k}{k}-\binom{m+k-2}{k-2}\right].
\end{equation}
\end{theorem}

\begin{corollary}\label{cor:multiplicities}
The number of distinct principal curvatures and their multiplicities
alone do not determine the Hamiltonian stability of the Gauss image
of a compact isoparametric hypersurface in a sphere.
\end{corollary}

The OT--FKM families with Clifford parameters $(6,9)$ and $(9,6)$
both have $g=4$ and the same unordered pair of multiplicities
$\{6,9\}$ \cite[\S6.3]{FKM}.
For the inhomogeneous $(6,9)$ family, Theorem~\ref{thm:summary}
gives $\lambda_1=28<30=n$, so the Gauss image is Hamiltonian unstable.
Its Hamiltonian index is $\binom{8}{2}-1=27$, since only $k=2$
contributes to \eqref{eq:index}.
The homogeneous $(9,6)$ family is of type EIII \cite[Table~1]{MO2014}.
Its Gauss image is strictly Hamiltonian stable with $\lambda_1=30$
\cite[Theorem~1.1 and \S2]{MO2015}. Ma and Ohnita list the
multiplicities in increasing order.

The Gauss image of the inhomogeneous $(6,9)$ family is nevertheless
Hamiltonian non-displaceable \cite[Proposition~5.1, p.~808]{IMMO}.

\begin{table}[htbp]
\centering
\caption{The stable inhomogeneous families. Indefinite $(4,3)$ is
congruent to $(3,4)$. Definite $(4,3)$ is homogeneous.}\label{tab:main}
\begin{tabular}{@{}lrrrrr@{}}
\toprule
Clifford parameters & $n$ & $\lambda_1$ & $\lambda_2$ & $n_H$ & $\dim E_{n+2}$\\
\midrule
$(3,4)$ &14&14&16&104&134\\
$(7,8)$ &30&30&32&467&551\\
Definite $(8,7)$ &30&30&32&459&516\\
Indefinite $(8,7)$ &30&30&32&460&517\\
\bottomrule
\end{tabular}
\end{table}

\begin{theorem}\label{thm:sharp}
Let $L$ be as in Theorem~\ref{thm:summary}. The first Laplace
eigenvalue above $n$ is $n+2$.
If $f\in C^\infty(L,\R)$ is orthogonal in $L^2(L)$
to every $E_\lambda$ with $0<\lambda\le n$,
the second variation $\mathcal Q_H(f)$ of volume in the direction
$J\grad f$ satisfies
\begin{equation}\label{eq:sharp}
 \mathcal Q_H(f)\ \ge\ 2\int_L|\grad f|^2\,dV .
\end{equation}
The constant is optimal. Equality holds precisely for
$f\in\R\oplus E_{n+2}$.

For the families in Table~\ref{tab:main}, the orthogonality
condition reduces to $f\perp E_n$. The eigenvalues $\lambda_1=n$
and $\lambda_2=n+2$ have the multiplicities listed there.
\end{theorem}

For a skew endomorphism $R$ and a symmetric endomorphism $S$
of $\R^{n+2}$, put $S[v]=\inner{Sv}{v}$ and
\begin{equation}\label{eq:potentials}
 h_R=\inner{Rx}{\nu},\qquad
 A_S=S[x]+S[\nu]-\frac{\tr S}{\ell}.
\end{equation}
The functions $h_R$ span $E_n$. For $S=v\otimes v$ with $|v|=1$,
$A_S$ is the centered squared length of the projection of $v$
onto the Gauss plane. For definite $(8,7)$ the functions $A_S$
span $E_{n+2}$. For indefinite $(8,7)$ their span has codimension
one in $E_{n+2}$. For $(3,4)$ and $(7,8)$ the orthogonal complement
of this span in $E_{n+2}$ is the pullback of the first positive
eigenspace of the projective base. These complements have dimensions
$9$ and $35$, respectively. Proposition~\ref{prop:nextspace}
describes the full eigenspaces.

\subsection{Total degree}
Choose the regular leaf $F=0$ in the OT--FKM construction of
Section~\ref{sec:class}. Let $\mathcal P_d$ be the space of functions
on $L$ whose lifts are restrictions of polynomials of total degree
at most $d$ in the pair $(x,\nu)$. Corollary~\ref{cor:degree}
shows that the least $d$ for which $E_{n+2}\subset\mathcal P_d$
is $2$ for definite $(8,7)$ and $4$ for the other three stable families.
Among the unstable inhomogeneous families, this least degree is
unbounded even for fixed $m=3$ (see Corollary~\ref{cor:unstable-degree}
and the examples that follow).

The following result applies to all OT--FKM families, including
the homogeneous ones.

\begin{theorem}\label{thm:finite}
For every OT--FKM family, $\mathcal P_d$ is $\Delta$-invariant for
each integer $d\ge0$. If $m_*=\min\{m,m'\}>1$ and $d$ is even,
the spectrum of $\Delta$ on $\mathcal P_d^\perp$ lies strictly above
\begin{equation}\label{eq:cutoff}
 C_d=\frac{m_*-1}{n}(d+2)(d+n+2).
\end{equation}
In particular, every eigenfunction with eigenvalue at most $C_d$
belongs to $\mathcal P_d$.
\end{theorem}

For instance, when $\{m,m'\}=\{7,8\}$, we have $C_2=136/5$
and $C_4=216/5$. Thus in all three stable families of
dimension thirty, every eigenfunction with eigenvalue at most $32$
has a polynomial representative of degree at most four.

\subsection{Outline of the proof}
On the fourfold cover of $L$, each fiber over the Clifford sphere
is a copy of the positive focal manifold $M_+$. Horizontal transport
acts by linear isometries on the fibers, so we can decompose
functions according to polynomial degree in the fiber variable.
Only even fiber degrees occur on the quotient. Fiber degree
counts only the variable $y$ on $M_+$ and may differ from the
total degree in $(x,\nu)$.

For every inhomogeneous family, the vertical estimate in
Section~\ref{sec:fibre} excludes fiber degrees at least four
for eigenvalues strictly below $n+2$. In degree zero the eigenvalues
of the projective base are even integers, so none lies in $(n,n+2)$.
In degree two the coefficients form a symmetric matrix field on
the sphere. An odd Poincar\'e inequality identifies the rotation
potentials at $n$. Orthogonality to these potentials produces an
even field of mean zero. The stronger inequality for this field
gives the gap of two and identifies the plane projections at
$n+2$ (Sections~\ref{sec:threshold} and~\ref{sec:gap}).

Among the presentations in Table~\ref{tab:main}, only the two
$(8,7)$ models can contribute a component of fiber degree four
at $n+2$. In Section~\ref{sec:quartic} we reduce both cases to
quadratic forms on two copies of $\R^{16}$. The relative sign of the two Clifford
actions decides whether a nonconstant quartic survives.
Sections~\ref{sec:ranks} and~\ref{sec:equality} give the dimensions
and the equality cases. Section~\ref{sec:degree} treats total
degree in $(x,\nu)$ by normal extension. The examples in
Appendix~\ref{app:examples} illustrate which low eigenvalues can
be detected by a few explicit coordinates in dimension thirty.

\section{Hamiltonian variations and the Clifford model}\label{sec:class}

\subsection{The variational problem}
Let $L$ be a closed, connected minimal Lagrangian submanifold
of $Q_n$, and let $f\in C^\infty(L,\R)$.
Oh's second variation formula \cite{Oh} for a normal variation
with variational field $J\grad f$ gives
\begin{equation}\label{eq:second}
 \mathcal Q_H(f)=\int_L\big((\Delta f)^2-n|\grad f|^2\big)\,dV
 =\sum_{\lambda>0}\lambda(\lambda-n)\norm{f_\lambda}_2^2,
\end{equation}
where $f_\lambda$ is the orthogonal projection of $f$ onto $E_\lambda$.
We integrate with the volume density, since $L$ need not be orientable.
Constants generate the zero variation. Stability means that the form
is nonnegative.

The functions $h_R$ in \eqref{eq:potentials} are the ambient rotation
potentials restricted to $L$. Indeed a tangent vector to the oriented
Grassmannian at $(x,\nu)$ is represented by a pair $(X,Y)$ perpendicular
to the plane. The derivative of $h_R$ on this vector equals
$\inner{RX}{\nu}+\inner{Rx}{Y}$. Up to sign, this pairs the
infinitesimal rotation with $(X,Y)$ by the K\"ahler form.
The normal component on $L$ is therefore $\pm J\grad h_R$
\cite[pp.~282--283]{MO2014}. More generally, an ambient
Hamiltonian Killing field generates a family of minimal
submanifolds. Its normalized potential $f$ on $L$ therefore
satisfies the polarized equation $\mathcal Q_H(f,g)=0$ for
every test function $g$. By \eqref{eq:second} this gives
$\Delta(\Delta-n)f=0$, hence $f\in E_n$.

\subsection{Choice of leaf}
Write $N=n+2=2\ell$ and $h=m+1$. A symmetric Clifford system
$P_0,\ldots,P_m$ on $\R^N$ satisfies
$P_iP_j+P_jP_i=2\delta_{ij}\Id$. We assume $m\ge1$ and
$m'=\ell-m-1>0$. The OT--FKM polynomial is
\[
 F(v)=|v|^4-2|q(v)|^2,\qquad q_i(v)=P_i[v],\qquad
 q(v)=(q_0(v),\ldots,q_m(v))^t .
\]
The regular levels on $S^{N-1}$ have alternating multiplicities
$m,m',m,m'$ \cite[\S4.1]{FKM}. Their oriented Gauss images agree
for compatible normals, since moving along a normal geodesic rotates
the frame in its plane. Reversing the normal induces an isometry.
We choose $M=\{F=0\}\cap S^{N-1}$ with normal pointing toward
$M_+=\{q=0\}\cap S^{N-1}$. On $M$,
\begin{equation}\label{eq:leaf}
 B=\sum_i q_i(x)P_i,\qquad |q(x)|^2=\tfrac12,\qquad
 B^2=\tfrac12\Id,\qquad \nu=x-2Bx .
\end{equation}
The last equality follows by differentiating $F$.
Write $\bg=\mathcal G^*g_Q=|dx|^2+|d\nu|^2$ on the cover and
$\bDelta$ for its Laplacian. The metric formula follows by
differentiating $x\wedge\nu$, since $dx$ and $d\nu$ are perpendicular
to the plane. We use $\Gamma(f,g)=
\inner{\grad_{\bg}f}{\grad_{\bg}g}$.

\subsection{Which multiplicities occur?}
M\"unzner \cite{MunznerI,MunznerII} proved that the number of
distinct principal curvatures belongs to $\{1,2,3,4,6\}$.
All examples with $g\le3$ are homogeneous.
For $g=6$ the two cases allowed by Abresch's restriction are
homogeneous \cite{DN,Miyaoka6}. For $g=4$, Stolz's multiplicity
theorem gives, up to interchange, the OT--FKM list and the pairs
$(2,2)$ and $(4,5)$ \cite[Theorem~5.3]{ChiSurvey}.
The classification up to congruence implies that all inhomogeneous
examples are of OT--FKM type \cite[\S\S5--6]{ChiSurvey}.
For $\{7,8\}$ see \cite[Theorem~7.1 of the preprint]{ChiIV}
for the cases other than the Ozeki--Takeuchi example, and
\cite[\S5.9]{FKM} for the Clifford presentation of that example.

\begin{lemma}\label{lem:list}
For an inhomogeneous family one has $m\ge3$, $\ell$ even and
$m'\ge m-1$. Up to congruence, the families with $m'\le m+2$
are precisely those in Table~\ref{tab:main}. Every other one
satisfies $m'>m+2$.
\end{lemma}
\begin{proof}
By \cite[\S3.5]{FKM}, $\ell=k\delta(m)$ for an integer $k\ge1$, with
\[
\begin{array}{c|rrrrrrrr}
m&1&2&3&4&5&6&7&8\\ \hline
\delta(m)&1&2&4&4&8&8&8&8
\end{array}
\qquad \delta(m+8)=16\delta(m).
\]
The cases $m=1,2$ are homogeneous, so $\ell$ is even in our range.
For $m'\le m+2$ we need $m+1<k\delta(m)\le2m+3$.
For $3\le m\le9$ this gives
\[
 (3,4),\ (4,3),\ (5,2),\ (6,1),\ (7,8),\ (8,7),\ (9,6).
\]
For $10\le m\le17$ the table gives $\delta(m)>2m+3$, and
periodicity propagates this inequality. The pairs $(5,2),(6,1)$
and $(9,6)$ in the displayed order are homogeneous. Definite
$(4,3)$ is homogeneous and indefinite $(4,3)$ is congruent to
$(3,4)$. Both $(8,7)$ systems are inhomogeneous and are distinct
from each other and from $(7,8)$. These assertions and the
inhomogeneity of $(3,4)$ and $(7,8)$ follow from
\cite[\S\S5.2, 5.4, 6.1, 6.3--6.7]{FKM}.
\end{proof}
We use the $(3,4)$ presentation of its congruence class whenever
we discuss the four stable models.

\section{The Clifford sphere and the fiber decomposition}\label{sec:fibre}

We work on the fourfold cover of $L$. The choice of the leaf
$F=0$ gives a global trivialization in which we can separate
polynomial degrees on the fibers while allowing arbitrary smooth
coefficients on the base.

\subsection{The metric in focal coordinates}
Identify the unit sphere $\Sigma=S^m$ with the set of matrices
$P=\sum_i p_iP_i$ for $|p|=1$. The norm on the span of the
generators is the one for which they form an orthonormal basis.
For $y\in M_+$ let $w=Py$ and put $c=\cos(\pi/8)$, $s=\sin(\pi/8)$.
Then
\begin{equation}\label{eq:frame}
 x=cy+sw,\qquad \nu=sy-cw,\qquad
 q(x)=p/\sqrt2,\qquad \mathcal G(x)=-y\wedge w .
\end{equation}
Indeed $PP_iP=2p_iP-P_i$, so $w\in M_+$, and
$\inner{P_i y}{w}=p_i$. Now \eqref{eq:leaf} gives the normal.
Conversely, given $x\in M$, let $p=\sqrt2 q(x)$ and
$y=(c\Id-sP)x/(c^2-s^2)$. The same identities give $|y|=1$,
$q(y)=0$ and \eqref{eq:frame}. This identifies the cover with
$M_+\times\Sigma$. A generator of its deck group is
\begin{equation}\label{eq:deck}
 \tau(y,P)=(Py,-P),\qquad (y,w)\longmapsto(w,-y).
\end{equation}
It fixes the bivector, has order four and acts on $(x,\nu)$ by
$(-\nu,x)$. In particular $\tau^2(y,P)=(-y,P)$.

For $Z\in T_yM_+$ and $Q\in T_P\Sigma$, the metric is
\begin{equation}\label{eq:metric}
 |Z|^2+|PZ+Qy|^2
   =2|Z-QPy/2|^2+\tfrac12|Q|^2.
\end{equation}
Here $PQ=-QP$, and the flow of the skew matrix $QP/2$
preserves $M_+$ since it rotates the span of the generators by
conjugation. Thus $QPy/2$ is tangent to $M_+$.
Projection onto $\Sigma$ is a Riemannian submersion for the
base metric $\frac12 g_\Sigma$, with $g_\Sigma$ the unit sphere
metric. Each fiber on the cover carries twice the induced metric
of $M_+$. By \eqref{eq:deck}, $(y,P)\mapsto[P]$ induces the
projection from $L$ onto $\R P^m(1/\sqrt2)$ with fiber
$M_+/\{\pm1\}$. Horizontal transport acts on the lifted fibers by
orthogonal transformations of $\R^N$.

Write $\Delta_+$ for the Laplacian of $M_+$ in the unit sphere
and set $D_Q f=df(QPy/2,Q)$. The volume density of \eqref{eq:metric}
is a constant multiple of the product density. Splitting the
Dirichlet form therefore gives
\begin{equation}\label{eq:split}
 \bDelta=\tfrac12\Delta_++2D^*D ,
\end{equation}
where the adjoint uses the unit sphere metric on $\Sigma$.
In particular, a spherical harmonic $H_k(p)$ of degree $k$ has
eigenvalue $2k(k+m-1)$, and a nonzero such function descends
exactly when $k$ is even. Thus every OT--FKM family with
$m'>m+2$ has an unstable Gauss image. The degree-two base harmonics
alone give $\binom{m+2}{2}-1$ negative directions since
$4(m+1)<n$. For the analogous construction with the first
fundamental form see Solomon \cite[Theorem~1.3]{Solomon}.

\subsection{The vertical estimate}
Let $\V_j$ consist of restrictions to $M_+$ of homogeneous
polynomials of degree $j$ in $y$, with $\V_j=0$ for $j<0$.
Multiplication by $|y|^2$ gives $\V_{j-2}\subset\V_j$. Define
\[
 \W_j=\V_j\ominus\V_{j-2},\qquad
 \Res_j u=\pr_{\W_j}(u|_{M_+}).
\]
The orthogonal sum of the $\W_j$ is dense in $L^2(M_+)$ by
antipodal parity and polynomial density. We also write $\W_j$
for the space of functions on the cover whose slices lie in $\W_j$.
We identify functions on $L$ with their deck-invariant lifts.

\begin{lemma}\label{lem:fischer}
Fiberwise projection onto $\W_j$ commutes with $\bDelta$ and
with pullback by $\tau$. Every nonzero eigenfunction in $\W_j$
has eigenvalue
\begin{equation}\label{eq:verticalbound}
 \lambda\ge \tfrac12j(j+2m'-2).
\end{equation}
If equality holds for $f$, then $Df=0$ and, for every $P$, the
unique representative $u_P\in(\ker\Res_j)^\perp$ satisfying
$\Res_j u_P=f(\cdot,P)$ obeys
$du_P|_y(P_i y)=0$ for all $i$ and all $y\in\R^N$.
Here the orthogonal complement is taken with respect to the
Fischer inner product.
\end{lemma}
\begin{proof}
The focal manifold $M_+$ is minimal in the unit sphere and has
orthonormal normal frame $P_0y,\ldots,P_my$
\cite[\S\S2.8, 4.2, 4.5]{FKM}. For a homogeneous polynomial $u$ of
degree $j$ put $\Pdiff_i u(y)=du_y(P_i y)$ and
$\Delta_0=\sum_a\partial_a^2$. The Euclidean Hessian in the
radial direction is $j(j-1)u$ on the sphere, and in the direction
$P_i y$ it is $\Pdiff_i^2u-ju$. Subtracting these terms from the
Euclidean trace and using $\dim M_+=n-m$ yields
\begin{equation}\label{eq:vertical}
 \Delta_+(u|_{M_+})=
 \left.\left(j(j+2m'-2)u+\sum_i\Pdiff_i^2u-\Delta_0u\right)
 \right|_{M_+}.
\end{equation}
Thus $\Delta_+$ preserves $\V_j$ and hence $\W_j$ by
self-adjointness. The projection to $\W_j$ also commutes with
$D$ and $\tau^*$, since horizontal transport and $y\mapsto Py$
are linear isometries preserving $M_+$. By \eqref{eq:split}
it commutes with $\bDelta$.

Projection in \eqref{eq:vertical} kills the lower degree term, so
\begin{equation}\label{eq:fischer}
 \Delta_+\Res_j=\Res_j\left(j(j+2m'-2)\Id+\sum_i\Pdiff_i^2\right).
\end{equation}
For the Fischer inner product
$\inner{y^\alpha}{y^\beta}=\alpha!\delta_{\alpha\beta}$,
multiplication by $y_a$ is adjoint to $\partial_a$.
Thus $\Pdiff_i$ is self-adjoint since $P_i$ is symmetric.
The sum of squares preserves $\ker\Res_j$ by \eqref{eq:fischer}
and also its Fischer orthogonal complement. On that complement
$\Res_j$ is an isomorphism onto $\W_j$. Similarity gives the
vertical spectral bound $j(j+2m'-2)$ without identifying the two
inner products.

Equation~\eqref{eq:split} proves \eqref{eq:verticalbound}.
At equality the horizontal energy vanishes and the vertical bound
is attained on every slice by smoothness. For the stated
representative, $\sum_i\Pdiff_i^2u_P$ then belongs to both
$\ker\Res_j$ and its orthogonal complement. Pairing with $u_P$
gives $\Pdiff_i u_P=0$ as polynomial identities.
\end{proof}

For an eigenfunction on $L$, each nonzero fiber component of its lift
is a deck-invariant eigenfunction with the same eigenvalue.
By \eqref{eq:deck} only even $j$ occur. If $m'\ge m-1$, every
nonzero component with $j\ge4$ has eigenvalue at least $4(m'+1)>n$.
The next section treats the remaining nonconstant fiber degree,
$j=2$, at and below $n$.

\section{The quadratic energy and the stability threshold}\label{sec:threshold}

We use the Frobenius inner product $\inner ST=\tr(S^tT)$ on real
matrices and write $\sym B=(B+B^t)/2$. On $\Sym(\R^N)$ the inner
product reduces to $\tr(ST)$. In this space we set
\[
 K=\ker\Res_2,\qquad E=K^\perp,\qquad
 \Act(S)=\tfrac12\sum_{i=0}^m(S+P_iSP_i),
\]
identifying $S$ with $S[y]$. Formula~\eqref{eq:vertical} gives
\begin{equation}\label{eq:qplus}
 \Delta_+ S[y]=4m'S[y]+4\Act(S)[y]-2\tr S .
\end{equation}
Integrate with the probability measure $d\mu_+$ on $M_+$.
Since $P_i$ preserves this measure and $m'+h=\ell$, one obtains
\begin{equation}\label{eq:average}
 \int_{M_+}S[y]\,d\mu_+=\frac{\tr S}{N},\qquad
 \Res_2 S=S[y]-\frac{\tr S}{N}.
\end{equation}
Thus $K$ consists of the forms constant on $M_+$ and $E$
consists of trace-free matrices orthogonal to $K$.
A function in $\W_2$ has a unique representative $T(P)\in E$,
with value $y^t T(P)y$.

\subsection{The coefficient operator}
On symmetric matrix fields over the unit sphere $\Sigma$ the
horizontal derivative is
\[
 D_QT=\partial_QT-[QP/2,T].
\]
Indeed this is the result of differentiating the quadratic form
with $y'=QPy/2$. The connection preserves $K$ and $E$ since its
parallel transports are orthogonal conjugations preserving $M_+$.
On $E$ it preserves both the Frobenius metric and the metric
induced by $\Res_2$ from $L^2(M_+)$. For either metric the
connection Laplacian is the negative trace of the second covariant
derivative. Each conjugation $S\mapsto P_iSP_i$ is self-adjoint
and preserves $K,E$. It follows from \eqref{eq:split} and
\eqref{eq:qplus} that
\begin{equation}\label{eq:coeff}
 \bDelta\Res_2 T=\Res_2\Op T,\qquad
 \Op=2m'\Id+2\Act+2D^*D.
\end{equation}
The operator $\Op$ is self-adjoint for the integrated Frobenius
product and commutes with projection onto $E$.

For a symmetric matrix field $T$, define
\begin{equation}\label{eq:signs}
 T_\pm=\tfrac12(T\pm PTP),\qquad A=T_-,\qquad U=PT_+ .
\end{equation}
Thus $A$ anticommutes with $P$, and $U$ is symmetric and commutes
with $P$. If $T$ is the unique representative of a descending
function, then $T(-P)=PT(P)P$ by \eqref{eq:deck}, since conjugation
by $P$ preserves $E$. In particular $A$ and $U$ are
odd matrix fields. We use $d$ for entrywise differentiation on
the unit sphere and $\|\cdot\|$ for the integrated Frobenius norm
with probability measure.

\begin{lemma}\label{lem:energy}
For every symmetric matrix field on $\Sigma$ one has pointwise
\begin{equation}\label{eq:energy}
 |DT|^2+\inner{\Act(T)}T=|dA|^2+|dU|^2+|T_+|^2 .
\end{equation}
\end{lemma}
\begin{proof}
For a unit tangent $Q$ at $P$, $[QP/2,P]=Q$, so $D_QP=0$.
If $PVP=\epsilon V$, the two terms of
$\partial_QV=D_QV+[QP/2,V]$ have opposite signs under
conjugation by $P$ and hence are orthogonal. Also
\[
 [QP/2,V]=\tfrac12 QP(V-\epsilon QVQ).
\]
For $V=A,U$ the squared norms of the commutators are respectively
\[
 \tfrac12\big(|T_-|^2+\inner{T_-}{QT_-Q}\big),\qquad
 \tfrac12\big(|T_+|^2+\inner{T_+}{QT_+Q}\big).
\]
Since $D_QU=PD_QT_+$, the connection terms give $|D_QT|^2$.
Compute $\Act$ in the frame consisting of $P$ and an orthonormal
basis of its tangent space. Conjugation by each tangent vector
preserves the sign spaces, and the contribution of $P$ to
$\inner{\Act(T)}T$ is $|T_+|^2$. Summation proves the identity.
\end{proof}

\begin{lemma}\label{lem:potentials}
On every OT--FKM Gauss image,
$h_R\in E_n$ and $A_S\in E_N$. Both lie in $\W_2$.
Each of the two eigenvalues occurs.
\end{lemma}
\begin{proof}
Set $Z=[R,P]$ and $\Psi=(S+PSP)/2$. We claim that
$\Op Z=nZ$ and $\Op\Psi=N\Psi$ on the full coefficient space.
In fact, polarizing \eqref{eq:energy} against an arbitrary symmetric
field $V$ and integrating gives
\[
 \tfrac12\inner{(\Op-2m'\Id)T}{V}_{L^2}
 =\inner{dT_-}{dV_-}_{L^2}
 +\inner{d(PT_+)}{d(PV_+)}_{L^2}
 +\inner{T_+}{V_+}_{L^2}.
\]
Now $Z=Z_-$ is linear in $p$, and $\Psi=\Psi_+$ has
$P\Psi=(PS+SP)/2$ linear in $p$. Integration by parts using
$\Delta_\Sigma p_i=mp_i$ gives the claim. By \eqref{eq:frame}
and \eqref{eq:average},
\[
 \Res_2 Z=-2\inner{Ry}{Py}=2h_R,\qquad
 \Res_2\Psi=A_S/2.
\]
Apply \eqref{eq:coeff}. At a fixed point $x_0$ choose $R$ with
$Rx_0=\nu(x_0)$ and take $S=x_0\otimes x_0$. The respective
values are $1$ and $1-1/\ell$.
\end{proof}

\subsection{Below and at the threshold}
For a nonzero descending eigenfunction
in $\W_2$, its $E$-valued representative satisfies $\Op T=\lambda T$.
By \eqref{eq:energy} and the odd Poincar\'e inequality,
\begin{equation}\label{eq:odd}
 \begin{aligned}
 (\lambda-2m')\|T\|^2
 &=2\big(\|dA\|^2+\|dU\|^2+\|U\|^2\big)\\
 &\ge 2m\|T\|^2+2\|U\|^2 ,
 \end{aligned}
\end{equation}
since $\|T\|^2=\|A\|^2+\|U\|^2$. Thus $\lambda\ge n$.
If $\lambda=n$, then $U=0$ and $T=A$ is a first harmonic.
Write $T=\sum p_iT_i$ and $\{V,W\}=VW+WV$. Polarizing
$\{P,T\}=0$ gives
\[
 \{P_i,T_j\}+\{P_j,T_i\}=0 .
\]
Suppose the coefficients with indices below $k$ have already
been eliminated. Then the current $T_k$ anticommutes with
$P_0,\ldots,P_k$. The skew matrix $R_k=T_kP_k/2$ commutes with
$P_i$ for $i<k$ and satisfies $[R_k,P_k]=T_k$.
Subtract $[R_k,P_j]$ from each $T_j$. This preserves the relations
because $\{P,[R_k,P]\}=[R_k,P^2]=0$. Induction gives $T=[R,P]$
with $R=\sum_kR_k$.

\begin{proof}[Proof of Theorem~\ref{thm:summary}]
By Lemma~\ref{lem:list}, $m'\ge m-1$. Lemma~\ref{lem:fischer}
and \eqref{eq:odd} imply that every eigenfunction with
$0<\lambda<n$ is constant on the fibers. Thus pullback from
$\R P^m(1/\sqrt2)$ identifies the entire eigenspace at each such
$\lambda$ by \eqref{eq:split}. The first positive
eigenvalue of the base is $4(m+1)$. Together with
Lemma~\ref{lem:potentials} this proves \eqref{eq:first}. The
multiplicity at $2k(k+m-1)<n$ for positive even $k$ is the
dimension of the degree $k$ spherical harmonics on $S^m$.
Subtracting the dimensions of the spaces of homogeneous
polynomials of degrees $k$ and $k-2$ gives \eqref{eq:index}.

At $\lambda=n$ a base harmonic would require
$k(k+m-1)=\ell-1$, impossible since $k$ and $\ell$ are even.
The only remaining degree is two. The preceding elimination
and Lemma~\ref{lem:potentials} identify $E_n$ with the rotation
potentials. Finally, $4(m+1)<n$ is equivalent to $m'>m+2$.
Lemma~\ref{lem:list} and \eqref{eq:second} give the asserted
criterion and the four stable families.
\end{proof}

\section{The gap above the rotation potentials}\label{sec:gap}
To prove the gap from $n$ to $N=n+2$, we need a stronger estimate
for the anticommuting field $A$. When $U=0$, \eqref{eq:odd} gives
only $\lambda\ge n$. Orthogonality to the rotation potentials
gives an even matrix field of mean zero. We can therefore use
the Poincar\'e inequality for even functions on the sphere.

\begin{proposition}\label{prop:gap}
Let $T$ be the $E$-valued representative of a descending eigenfunction
in $\W_2$ of eigenvalue $\lambda>n$. Then
\begin{equation}\label{eq:gap}
 (\lambda-N)\|T\|^2\ge 2\|T_-\|^2 .
\end{equation}
Moreover, with $\AAp=\{A_S:S\in\Sym(\R^N)\}$, one has
$E_N\cap\W_2=\AAp$.
\end{proposition}
\begin{proof}
By Lemma~\ref{lem:potentials} the matrix field $[R,P]$ satisfies
the coefficient equation at $n$. Self-adjointness of $\Op$ in
the Frobenius metric gives, for every constant skew matrix $R$,
\[
 0=\int_\Sigma\tr(T[R,P])=\int_\Sigma\tr([P,T]R).
\]
Here and below the sphere has probability measure. Since
$[P,T]=2PA$ is skew, we conclude that
\begin{equation}\label{eq:meanzero}
 \int_\Sigma PA=0 .
\end{equation}
This argument uses self-adjointness on the coefficient space
itself. No isometry property of $\Res_2$ is needed.

The product $PA$ is even. At a unit tangent vector $Q$ set
$H=\partial_QA$. Differentiate $PA+AP=0$ and multiply on the
left by $P$. Using $AP=-PA$ gives
\[
 \sym(PQA)=-\tfrac12(H+PHP)=-H_+ .
\]
Since $H$ is symmetric and $H_+$ is its orthogonal projection
onto the matrices commuting with $P$, we obtain
\[
 |\partial_Q(PA)|^2=|PQA+H|^2
     =|A|^2+|H|^2-2|H_+|^2 .
\]
The first nonconstant even eigenvalue on $S^m$ is $2(m+1)$.
Using \eqref{eq:meanzero} and summing over the tangent frame yields
\[
 2(m+1)\|A\|^2\le\|d(PA)\|^2\le m\|A\|^2+\|dA\|^2 .
\]
Thus $\|dA\|^2\ge(m+2)\|A\|^2$. The odd field $U$ still satisfies
$\|dU\|^2\ge m\|U\|^2$. The identity in \eqref{eq:odd} now gives
\[
 (\lambda-2m')\|T\|^2\ge
 2(m+2)\|A\|^2+2(m+1)\|U\|^2 ,
\]
which is \eqref{eq:gap}.

At $\lambda=N$ we must have $A=0$ and equality for $U$ in the
odd Poincar\'e inequality. Hence $U=PT=\sum_i p_iU_i$ is linear.
Since $[P,U]=0$, polarization gives
\[
 [P_i,U_j]+[P_j,U_i]=0.
\]
There exists a symmetric matrix $S$ such that $U_i=\{P_i,S\}/2$
for every $i$.
To see this, suppose the current coefficients vanish for $i<k$.
Then $U_k$ commutes with $P_0,\ldots,P_k$, so $S_k=P_kU_k$ is
symmetric and anticommutes with $P_i$ for $i<k$. Subtracting
$\{P_j,S_k\}/2$ from every coefficient $U_j$ eliminates $U_k$
and keeps all earlier coefficients zero. The polarized relations
persist because $[P,\{P,S_k\}]=[P^2,S_k]=0$.
Summing the $S_k$ proves the assertion. It follows that
\[
 T=PU=(S+PSP)/2,\qquad \Res_2T=A_S/2 .
\]
Lemma~\ref{lem:potentials} gives the other inclusion.
\end{proof}

\begin{corollary}\label{cor:gap}
For every $L$ in Theorem~\ref{thm:summary}, there is no
spectrum in $(n,N)$, and $N$ is an eigenvalue. In particular,
$\lambda_2=N$ for the families in Table~\ref{tab:main}.
\end{corollary}
\begin{proof}
Let $\lambda>n$ be an eigenvalue. By Lemma~\ref{lem:fischer}
and \eqref{eq:deck}, each nonzero fiber component of a lifted
eigenfunction has even degree and descends with the same eigenvalue.

In degree zero, $\lambda=2k(k+m-1)$ for some even $k$. Since both
$\lambda$ and $n$ are even integers, $\lambda\ge N$.
In degree two, Proposition~\ref{prop:gap}
gives $\lambda\ge N$.
For $j\ge4$, Lemmas~\ref{lem:list} and~\ref{lem:fischer} give
\[
 \lambda\ge\tfrac12j(j+2m'-2)\ge4(m'+1)=N+2(m'-m+1)\ge N .
\]
Finally, $N$ occurs by Lemma~\ref{lem:potentials}.
The last assertion follows from Theorem~\ref{thm:summary}.
\end{proof}

Among the presentations in Table~\ref{tab:main}, only the two
$(8,7)$ models can contribute a term of fiber degree four to $E_N$. In these models the vertical bound is exactly $32$.
We determine its equality case next.

\section{The quartic component for the two \texorpdfstring{$(8,7)$}{(8,7)} families}\label{sec:quartic}

Here $N=32$. The two inequivalent irreducible real modules for nine
Clifford generators on $\R^{16}$ are distinguished by the sign of the
volume element \cite[\S3.5]{FKM}. Changing the signs of all nine
generators interchanges them. We may therefore write
\begin{equation}\label{eq:block}
 y=(a,b),\qquad P_i=\operatorname{diag}(\Gamma_i,\epsilon\Gamma_i),
 \qquad \Gamma_v=\sum_i v_i\Gamma_i ,
\end{equation}
where $\epsilon=1$ in the definite case and $\epsilon=-1$ in the
indefinite case. In the latter case put $Q(a,b)=(b,a)$ and $r=Q[x]$.
The two signs give the same bound on the eigenvalue. The difference
lies in the restrictions of invariant quartics to $M_+$.

\begin{proposition}\label{prop:four}
In the definite case $E_{32}\cap\W_4=0$. In the indefinite case
\[
 E_{32}\cap\W_4=\R(r^2-1/16).
\]
\end{proposition}

\subsection{Reduction to invariant quartics}
Take the lift $f$ of a function in $E_{32}\cap\W_4$.
By Lemma~\ref{lem:fischer}, $Df=0$ and each Fischer representative
$u_P$ satisfies $\Pdiff_i u_P=0$ on all of $\R^{32}$.
Taking commutators gives
\[
 [\Pdiff_i,\Pdiff_j]u_P(y)=-2(du_P)_y(P_iP_j y)=0,\qquad i\ne j.
\]
Thus $u_P$ is invariant under the connected group generated by
the rotations $\exp(tP_iP_j)$. This action preserves $M_+$ and
commutes with the projection onto $\W_4$ in the $y$ variable.
For fixed $P$, the slice $f_P=\Res_4u_P$ is therefore invariant
under these rotations. If $H=\sum_i h_iP_i\in T_P\Sigma$, then
$H\perp P$ gives $HP=\sum_{i<j}(h_ip_j-h_jp_i)P_iP_j$.
Thus $HPy/2$ is tangent to the group orbit of $y$, and
\[
 0=D_H f=\partial_H f+(df_P)_y(HPy/2)=\partial_H f .
\]
Since $\Sigma=S^8$ is connected, $f$ is independent of $P$.
We can fix a single representative $u$ and write $f=\Res_4u$.

The identities on the full polynomial space will let us control
$\Res_4u$ without computing the kernel of $\Res_4$. We first
show that only the part of $u$ of bidegree $(2,2)$ in $(a,b)$
matters on $M_+$. We then find all possible pairings of its two
quadratic factors.

\subsection{Restriction to the focal manifold}
Write $\pi(a)=(\Gamma_i[a])_{i=0}^8$. For a unit vector
$e\in\R^9$ let $X,Y$ be the positive and negative eigenspaces
of $\Gamma_e$. Each has dimension eight, since $\Gamma_v$
interchanges them for a unit vector $v\perp e$. If $a=a_++a_-$
in this splitting and $a_+\ne0$, the vectors $\Gamma_v a_+$
for an orthonormal basis of $e^\perp$ form an orthogonal basis
of $Y$, all of length $|a_+|$. The components of $\pi(a)$
along the chosen vectors $v\in e^\perp$ are $2\inner{\Gamma_v a_+}{a_-}$. Thus
\begin{equation}\label{eq:hopf}
 |\pi(a)|^2=(|a_+|^2-|a_-|^2)^2+4|a_+|^2|a_-|^2=|a|^4 ,
\end{equation}
also when $a_+=0$.

On $M_+$ we have $\pi(a)+\epsilon\pi(b)=0$, so
$|a|^2=|b|^2=1/2$. Set $e=2\pi(a)$. Equality in
$|\Gamma_e[a]|\le |a|^2$ and its counterpart for $b$ give
\begin{equation}\label{eq:spinpair}
 \Gamma_e a=a,\qquad \Gamma_e b=-\epsilon b .
\end{equation}
Conversely, for a fixed unit $e$ these relations and the two
length conditions imply $(a,b)\in M_+$, since $\Gamma_v$
interchanges the eigenspaces for $v\perp e$.

Write $P_v=\sum_i v_iP_i$. The equations $\Pdiff_i u=0$ give
$u(\exp(tP_v)y)=u(y)$ for every $v$ and $t$. In particular,
at a point of $M_+$ we can take $v=e$ in \eqref{eq:spinpair}.
Writing $u_{j,4-j}$ for the bihomogeneous parts of $u$, we get
\[
 u(a,b)=u(e^t a,e^{-t}b)
       =\sum_{j=0}^4 e^{(2j-4)t}u_{j,4-j}(a,b).
\]
The equality holds for all $t$, so $u=u_{2,2}$ on $M_+$.
This step uses the polynomial identity on the ambient space,
since the rescaled pair need not lie on the focal manifold.

\subsection{Pairing the quadratic factors}
Fix a unit vector $v$ and write $y=y_++y_-$ in the positive and
negative eigenspaces of $P_v$. Here we count degrees in $y_+,y_-$
separately from the block degrees in $a,b$. Invariance under
$\exp(tP_v)$ forces each monomial of $u$ to have degree two in
each eigenspace. Since $P_v$ sends $y_-$ to $-y_-$ and fixes $y_+$,
each monomial acquires the factor $(-1)^2=1$. Thus $u(P_v y)=u(y)$.
Returning to the blocks in \eqref{eq:block}, we see that $P_v$
preserves their bidegrees. The sign $\epsilon$ disappears in degree two, so
\begin{equation}\label{eq:paired}
 u_{2,2}(\Gamma_v a,\Gamma_v b)=u_{2,2}(a,b).
\end{equation}

For $J\subset\{0,\ldots,8\}$ let $\Gamma_J$ be the product in
increasing order, with $\Gamma_\varnothing=\Id$. The matrices
with $|J|=0,1,4$ are symmetric. They form an orthogonal basis of
$\Sym(\R^{16})$. Indeed,
\[
 \Gamma_i\Gamma_J\Gamma_i
   =(-1)^{|J|-\mathbf 1_{\{i\in J\}}}\Gamma_J .
\]
Two sets with the same list of signs must coincide or be
complementary. The second possibility is excluded by $|J|\le4$.
The conjugations are orthogonal for the trace product, and the
matrices number $1+9+126=136$.

Expand $u_{2,2}$ in this basis in both variables.
Taking $v=e_i$ in \eqref{eq:paired} leaves only
$\Gamma_J[a]\Gamma_J[b]$. Taking $v=(e_i+e_j)/\sqrt2$ interchanges
$\Gamma_i,\Gamma_j$ by conjugation and negates the other
generators. The signs cancel between the two factors, so the
coefficients depend only on $|J|$. Each basis matrix has squared
norm $16$. Expanding $aa^t$ and $bb^t$ in the trace product gives
\[
 \sum_{|J|\in\{0,1,4\}}\Gamma_J[a]\Gamma_J[b]=16\inner ab^2.
\]
Consequently $u_{2,2}$ lies in the span of
\[
 |a|^2|b|^2,\qquad \pi(a)\cdot\pi(b),\qquad \inner ab^2 .
\]
On $M_+$ the first two are $1/4$ and $-\epsilon/4$.
In the definite case \eqref{eq:spinpair} also gives $a\perp b$,
so $\Res_4u=0$. In the indefinite case the projection kills
the two constants and leaves at most one dimension.

\subsection{The surviving line}
Assume $\epsilon=-1$. Then $Q$ anticommutes with all $P_i$. Thus
$r=Q[y]/\sqrt2$ by \eqref{eq:frame}, and
\[
 u_0(y)=Q[y]^2/2=2\inner ab^2
\]
restricts to the descending function $r^2$. We have
$\Pdiff_i u_0=0$ by anticommutation, and $Du_0=0$ because $Q$
commutes with every $P_iP_j$. Also $\Delta_0u_0=4|y|^2$ since
$Q^2=\Id$ and $\tr Q=0$. Equations
\eqref{eq:vertical} and \eqref{eq:split} give
\begin{equation}\label{eq:r2}
 \Delta_+ u_0=64u_0-4,\qquad \bDelta(r^2)=32r^2-2 .
\end{equation}
The pairs in \eqref{eq:spinpair} allow both parallel and orthogonal
$a,b$, so $r^2-1/16$ is a nonzero eigenfunction.

It remains to check that the entire function has fiber degree
four. Its degree-zero projection is constant in $P$ and vanishes
by \eqref{eq:r2}. The degree-two projection has a unique
representative $T\in E$ independent of $P$. The maps
$y\mapsto P_i y$ and $(a,b)\mapsto(a,-b)$ preserve $M_+$,
the degree spaces and $u_0$. Since the corresponding conjugations
preserve $E$, uniqueness makes $T$ invariant under all of them.
The block sign change makes $T$ block diagonal. Each diagonal
block commutes with all the $\Gamma_i$, hence is scalar by the
basis calculation above. The two block lengths are constant on
$M_+$, so $\Res_2T=0$. This proves Proposition~\ref{prop:four}.

\section{Quadratic restrictions and Hamiltonian nullity}\label{sec:ranks}
We compute the two ranks needed in Table~\ref{tab:main} from the
same restriction kernel. They are the ranks of the two maps
$\beta(R)=h_R$ and $\alpha(S)=A_S$ in \eqref{eq:potentials}.

\begin{theorem}\label{thm:rank}
In the order of Table~\ref{tab:main}, the Hamiltonian nullities
are $104,467,459,460$.
\end{theorem}

Let $V=\spn\{P_0,\ldots,P_m\}$. Denote by $Z_{\rm s}^+$ and
$Z_{\rm s}^-$ the symmetric matrices commuting and anticommuting,
respectively, with every $P_i$. Write $Z_{\rm a}^+$ for the skew
matrices commuting with every $P_i$.

\begin{lemma}\label{lem:kernel}
For the four presentations in Table~\ref{tab:main}, the kernel of
the map $S\mapsto\Res_2 S$ is
\begin{equation}\label{eq:kernel}
 K=V\oplus
 \begin{cases}
 \R\Id,& (3,4)\text{ and }(7,8),\\
 Z_{\rm s}^+,&\text{both }(8,7)\text{ cases}.
 \end{cases}
\end{equation}
\end{lemma}
\begin{proof}
The orthogonal involutions $J_i(S)=P_iSP_i$ commute and preserve
both $K$ and $\R\Id+V$. Take a trace-free simultaneous eigenvector
$S$ with $J_iS=\epsilon_i S$, and let $t$ count the positive signs.
By \eqref{eq:qplus}, $\Delta_+ S[y]=4(m'+t)S[y]$.
Removing the radial and normal components of $Sy$ gives
\[
 \tfrac14|\grad_+ S[y]|^2
   =|Sy|^2-S[y]^2-\sum_{i:\epsilon_i=1}(P_iS)[y]^2 .
\]
Here $\grad_+$ is the gradient on $M_+$, and terms with negative
sign vanish since $P_iS$ is skew. Put
\[
 a=\int_{M_+}S[y]^2\,d\mu_+,\qquad
 b_i=\int_{M_+}(P_iS)[y]^2\,d\mu_+,\qquad c=\tr(S^2)/N .
\]
Applying \eqref{eq:average} to $S^2$ and integrating by parts gives
\begin{equation}\label{eq:moment}
 (m'+t+1)a+\sum_{i:\epsilon_i=1}b_i=c .
\end{equation}

Suppose $0\ne S\in K\cap(\R\Id+V)^\perp$ is such a simultaneous
eigenvector. Then $a=0$ by \eqref{eq:average}. For each positive
sign $i$, $W=P_i S$ is symmetric, has trace zero since $S\perp P_i$,
and satisfies $W^2=S^2$. The positive signs of $W$ occur at $i$
and at the negative signs of $S$. Their number is $h-t+1$.
Equation~\eqref{eq:moment} applied to $W$ gives
\[
 (\ell-t+2)b_i\le c,\qquad
 c=\sum_{i:\epsilon_i=1}b_i\le\frac{tc}{\ell-t+2}.
\]
Thus $2t\ge\ell+2$. For the first two families $\ell=2m+2$,
contrary to $t\le m+1$. For $(8,7)$ we have $\ell=2m$, forcing
$t=h$.

Conversely, take $S\in Z_{\rm s}^+$ in either $(8,7)$ model
and subtract its scalar part. For each $i$, conjugation by $P_j$
with $j\ne i$ gives $\tr(P_i S)=0$. Now $P_iS$ has only one
positive sign, at $i$. Applied to this matrix, \eqref{eq:moment}
reads $(m'+2)b_i+a=c$. Since $m'+2=h$, summing gives
$\sum_i b_i=c-a$. Substitution back into \eqref{eq:moment}
for $S$ gives $\ell a=0$. Thus $S\in K$. The scalar matrices
and $V$ plainly belong to $K$ in every case.
\end{proof}

\subsection{Traces of the common sign projections}
For $\eta,\sigma\in\{\pm1\}$, let $d_\eta^\sigma$ denote the
dimension of the simultaneous $\sigma$-eigenspace of the $J_i$
on the space of matrices satisfying $S^t=\eta S$.
For an index set $I$, let $P_I$ be the product of the $P_i$ with
$i\in I$ in increasing order, and put
$j=|I|$. The projection to the common sign space is
$2^{-h}\prod_i(\Id+\sigma J_i)$. In its expansion the term
for $I$ acts by $P_I\otimes P_I$ on two-tensors. The trace on
the symmetric or alternating part is half the sum or difference
of $(\tr P_I)^2$ and $\tr(P_I^2)$. Consequently
\begin{equation}\label{eq:characters}
 d_\eta^\sigma=2^{-h-1}\sum_I\sigma^j
 \left((\tr P_I)^2+\eta N(-1)^{j(j-1)/2}\right).
\end{equation}
For a nonempty even product conjugation by a generator in the
product changes its sign. For an odd product of length less than
$h$, use a generator outside it. Thus only the empty product and,
for $h=9$, the full product can have nonzero trace. In the latter
case the trace of the full product is $\pm32$ in the definite
case and zero in the indefinite case. Finally,
\[
 \sum_{j=0}^h\binom hj\sigma^j(-1)^{j(j-1)/2}
 =\Re(1+\sigma\mathrm i)^h+\Im(1+\sigma\mathrm i)^h .
\]
For $h=4,8,9$, the respective pairs of sums at $\sigma=1,-1$
are $(-4,-4),(16,16),(32,0)$. Substitution yields the first
three numerical columns of Table~\ref{tab:ranks}.

\begin{table}[htbp]
\centering
\caption{Dimensions for the restriction and rank calculations.
Here $\alpha(S)=A_S$ and $\beta(R)=h_R$.}\label{tab:ranks}
\begin{tabular}{@{}lrrrrrr@{}}
\toprule
Family & $d_+^+$ & $d_+^-$ & $d_-^+$ & $\dim K$ & $\dim\ker\alpha$
  & $\dim\ker\beta$\\
\midrule
$(3,4)$ &6&6&10&5&11&16\\
$(7,8)$ &3&3&1&9&12&29\\
Definite $(8,7)$ &3&0&1&12&12&37\\
Indefinite $(8,7)$ &2&1&0&11&12&36\\
\bottomrule
\end{tabular}
\end{table}

\begin{proof}[Proof of Theorem~\ref{thm:rank}]
By Lemma~\ref{lem:potentials}, $2h_R=\Res_2[R,P]$. Hence $h_R=0$
precisely when $[R,P_i]\in K$ for every $i$. As $[R,P_i]$
anticommutes with $P_i$, \eqref{eq:kernel} puts it in the span of
the $P_j$ for $j\ne i$. Equivalently $[R,V]\subset V$.
The action of $[R,\cdot]$ on $V$ is skew for the trace inner
product. The matrix $P_jP_i/2$ acts by $P_i\mapsto P_j$,
$P_j\mapsto-P_i$ and kills the remaining generators.
These elementary rotations form a basis of $\so(V)$. Subtracting
their linear combination leaves a matrix commuting with all $P_i$.
It follows that
\[
 \ker\beta=\spn\{P_iP_j:i<j\}\oplus Z_{\rm a}^+ .
\]
By Theorem~\ref{thm:summary},
$n_H=\binom N2-\binom h2-d_-^+$. Table~\ref{tab:ranks}
now gives the four values.
\end{proof}

\section{The equality spaces and their least degree}\label{sec:equality}

Let $\YY$ consist of the functions on $L$ whose lifts to the
fourfold cover are spherical harmonics of degree two in $p$.
These harmonics are even and hence descend to the projective base.
Recall that $\AAp$ consists of the centered plane projections $A_S$
in \eqref{eq:potentials}. Diagonalizing $S$ shows that the $A_S$
with $S=v\otimes v$ span $\AAp$.

\begin{proposition}\label{prop:nextspace}
For the four stable families in Table~\ref{tab:main}, the eigenspaces
at the second distinct positive eigenvalue are the following
orthogonal sums.
\[
\begin{array}{l|l|r}
\text{Family}&E_{n+2}&\dim E_{n+2}\\ \hline
(3,4)& \AAp\oplus\YY &134\\
(7,8)& \AAp\oplus\YY &551\\
\text{Definite }(8,7)&\AAp&516\\
\text{Indefinite }(8,7)&\AAp\oplus\R(r^2-1/16)&517
\end{array}
\]
\end{proposition}

\begin{lemma}\label{lem:plane-rank}
In the order of Table~\ref{tab:main}, the kernel of
$\alpha:S\mapsto A_S$ has dimension $11,12,12,12$.
Thus $\dim\AAp=125$ for $(3,4)$ and $\dim\AAp=516$ for each
of the three thirty-dimensional families in Table~\ref{tab:main}.
\end{lemma}
\begin{proof}
Since conjugation by every $P\in\Sigma$ preserves $K$ and $E$,
the identity $A_S=2\Res_2((S+PSP)/2)$ yields
\[
 A_S=0\quad\Longleftrightarrow\quad
 S_E+PS_EP=0\text{ for all }P\in\Sigma,
\]
where $S_E$ denotes projection onto $E$. The right-hand condition
is precisely anticommutation of $S_E$ with all $P_i$.
By Lemma~\ref{lem:kernel}, $Z_{\rm s}^-$ is orthogonal to $K$.
Thus $\ker\alpha=K\oplus Z_{\rm s}^-$. Adding $d_+^-$ to
$\dim K$ gives the kernel dimensions in Table~\ref{tab:ranks}.
Subtracting them from $N(N+1)/2$ proves the assertion.
\end{proof}

\begin{proof}[Proof of Proposition~\ref{prop:nextspace}]
In fiber degree zero the first positive value is $4(m+1)$.
For $(3,4)$ and $(7,8)$ this equals $N$, and the resulting
space $\YY$ has dimension $\binom{m+2}{2}-1$, namely $9$ and
$35$. The base contributes nothing at $N$ for $(8,7)$.
The degree-two part is exactly $\AAp$ by Proposition~\ref{prop:gap}.
Lemma~\ref{lem:fischer} leaves only degree four in the last two
models. Proposition~\ref{prop:four} gives respectively zero and
the line spanned by $r^2-1/16$. Orthogonality follows from the
fiber decomposition. Adding the dimensions to the ranks just
proved gives the table.
\end{proof}

\begin{proof}[Proof of Theorem~\ref{thm:sharp}]
By Corollary~\ref{cor:gap}, the first eigenvalue above $n$ is $N$.
Under the stated orthogonality condition, \eqref{eq:second}
and integration by parts give
\[
 \mathcal Q_H(f)-2\int_L|\grad f|^2\,dV
 =\sum_{\lambda\ge N}\lambda(\lambda-N)\|f_\lambda\|_2^2\ge0.
\]
The right side vanishes precisely for $f\in\R\oplus E_N$.
Since $E_N\ne0$, equality is attained by a nonconstant function, and
the constant is optimal.

For the families in Table~\ref{tab:main}, Theorem~\ref{thm:summary}
gives $\lambda_1=n$, so the orthogonality condition reduces to
$f\perp E_n$. The multiplicities of $n$ and $N$ follow from
Theorem~\ref{thm:rank} and Proposition~\ref{prop:nextspace},
respectively.
\end{proof}

\subsection{Dependence on the Clifford presentation}
The distinction between fiber and total degree is already visible
in dimension fourteen. Present the $(3,4)$ family instead as
indefinite $(4,3)$. Identify the two Gauss images by the congruence
in Section~\ref{sec:class}, reversing the plane orientation if needed.
The first positive eigenvalue of the new base is $20$,
so every function in $E_{16}$ has zero fiber average.
By Proposition~\ref{prop:gap}, the component of $E_{16}$ of fiber
degree two is still $\AAp$, of dimension $125$, since the plane
projections depend only on the Gauss image. For $j\ge6$ the bound \eqref{eq:verticalbound}
is at least $30$. Thus the nine-dimensional orthogonal complement
of $\AAp$ in $E_{16}$ has fiber degree four in this presentation
and fiber degree zero in the $(3,4)$ presentation.

\subsection{From fiber degree to total degree}
Fiber degree counts only the variable $y$. A function of $p$
alone has fiber degree zero, but its expression in $(x,\nu)$ can
have higher total degree. In particular $p_i=\sqrt2 P_i[x]$
on the zero level.

\begin{lemma}\label{lem:degree-two}
In the four stable models,
\[
 \mathcal P_1=\R,\qquad
 \mathcal P_3=\mathcal P_2=\R\oplus E_n\oplus\AAp .
\]
\end{lemma}
\begin{proof}
Average a representative polynomial under
$(x,\nu)\mapsto(-\nu,x)$. Its restriction is unchanged, and
the square of the transformation eliminates all odd terms under
averaging. The pure quadratic terms average to sums of the form
$S[x]+S[\nu]$, and only the skew part of a mixed term survives.
Thus \eqref{eq:potentials} gives all nonconstant terms up to
addition of constants. By Theorem~\ref{thm:summary} the $h_R$
span $E_n$. The three summands have distinct eigenvalues.
\end{proof}

\begin{corollary}\label{cor:degree}
The least $d$ such that $E_{n+2}\subset\mathcal P_d$ is $2$ for
definite $(8,7)$ and $4$ in each of the other three stable models.
\end{corollary}
\begin{proof}
The lemma gives $E_N\cap\mathcal P_3=\AAp$.
In the definite case $E_N=\AAp\ne0$. In the other three cases
the extra summand in Proposition~\ref{prop:nextspace} is nonzero
and belongs to $\mathcal P_4$, since $p_i$ and $r$ are quadratic
in $x$.
\end{proof}

\subsection{Unstable families}
Recall that $N=n+2=2\ell$. Let $d_N$ be the least $d$ such that
$E_N\subset\mathcal P_d$, and let $D_N$ be the least $d$ such that
$\mathcal P_d$ contains every eigenfunction with eigenvalue at most $N$.
For even $j\ge0$, let $\YY_j$ consist of functions on $L$ whose
lifts have the form $(y,P)\mapsto H_j(p)$, where $H_j$ is a
spherical harmonic of degree $j$ on $S^m$. Thus $\YY_2=\YY$.

\begin{corollary}\label{cor:unstable-degree}
Suppose that the Gauss image $L$ in Theorem~\ref{thm:summary}
is Hamiltonian unstable.
Let $k$ be the largest positive even integer with $k(k+m-1)\le\ell$.
Then
\[
 (E_N,d_N)=
 \begin{cases}
  (\AAp\oplus\YY_k,\,2k),& k(k+m-1)=\ell,\\
  (\AAp,\,2),& k(k+m-1)<\ell .
 \end{cases}
\]
In the first case the sum is orthogonal and $k\ge4$.
In both cases $D_N=2k$.
\end{corollary}

\begin{proof}
By Lemma~\ref{lem:list} and Theorem~\ref{thm:summary}, $m'>m+2$.
Thus $2(m+1)<\ell$, so $k$ exists and equality in $k(k+m-1)\le\ell$
requires $k\ge4$. Since $4(m'+1)>N$, Lemma~\ref{lem:fischer} and
\eqref{eq:deck} leave only fiber degrees zero and two at $N$. Proposition~\ref{prop:gap}
identifies the degree-two component with $\AAp$. By \eqref{eq:split},
the eigenvalues in degree zero are
$2j(j+m-1)$ for even $j$, giving the stated decomposition.

Let $\Pi_0$ denote fiber averaging, viewed as the orthogonal
projection onto $\W_0$. Then
\[
 \Pi_0\mathcal P_d=\mathcal P_d\cap\W_0
 =\bigoplus_{\substack{j\ge0\ \mathrm{even}\\ 2j\le d}}\YY_j .
\]
Indeed, $p_i=\sqrt2 P_i[x]$, so the right-hand side lies in
$\mathcal P_d\cap\W_0$, which is fixed by $\Pi_0$. Conversely,
take $f\in\mathcal P_d$ and write a representative of degree at
most $d$ in $(y,w)$ using the constant linear change of variables
\eqref{eq:frame}. For each term $B$ of bidegree $(a,b)$ with
$a+b\le d$ we have
\[
 \int_{M_+} B(y,Py)\,d\mu_+(y)
 =\int_{M_+} B(Pw,w)\,d\mu_+(w),
\]
since $P$ acts on $M_+$ as an isometric involution. The two
expressions represent the same function on $S^m$ by polynomials
in $p$ of degrees at most $b$ and $a$, respectively. Using
the lower of these two bounds for each term gives a polynomial
representative of $\Pi_0 f$ of degree at most $\lfloor d/2\rfloor$
in $p$. As $\Pi_0 f$ is even by \eqref{eq:deck}, spherical harmonic
decomposition proves the claim. Since $\Pi_0$ is an orthogonal projection,
$\YY_j\perp\mathcal P_{2j-1}$ for every positive even $j$.
Thus any nonzero element of $\YY_j$ has least total degree $2j$,
even after addition of an element of $\AAp\subset\W_2$.

By Lemma~\ref{lem:potentials}, $\AAp$ is nonzero and lies in
$\mathcal P_2$, while $\mathcal P_1=\R$ by \eqref{eq:deck}.
This proves the assertion for $E_N$. By Theorem~\ref{thm:summary},
the positive spectrum below $n$ comes from the base and $E_n$
consists of rotation potentials of degree two. Together with
Corollary~\ref{cor:gap} this gives $D_N\le2k$. The reverse
inequality follows since $\YY_k$ has eigenvalue $2k(k+m-1)\le N$.
\end{proof}

For every inhomogeneous family we obtain the sharp bound
\[
 d_N\le D_N\le\sqrt{2n+8}-2 .
\]
With our choice of Clifford presentation, the upper bound is
attained by either degree if and only if $m=3$ and $\ell=k(k+2)$
for some positive even integer $k$. In that case $d_N=D_N=2k$.

Indeed, in the unstable case let $k$ be as in
Corollary~\ref{cor:unstable-degree}. Since $m\ge3$,
\[
 (k+1)^2=k(k+2)+1\le k(k+m-1)+1\le\ell+1 .
\]
As $D_N=2k$ and $2n+8=4(\ell+1)$, this gives the upper bound.
Equality requires $m=3$ and $\ell=k(k+2)$, which in turn give
$d_N=D_N=2k$ by the corollary.
In the stable cases the only positive eigenvalue below $N$ is $n$
by Theorem~\ref{thm:sharp}, and $E_n\subset\mathcal P_2$ by
Lemma~\ref{lem:degree-two}. Thus $D_N=d_N\le4$ by
Corollary~\ref{cor:degree}. Since $n\ge14$, the only stable family
attaining the upper bound is $(3,4)$, for which $\ell=8$ and $k=2$.

For every even $k\ge4$, take $m=3$ and $\ell=k(k+2)$.
Since $4\mid\ell$ and $m'=\ell-4\ge20$, these families exist
and are inhomogeneous by \cite[\S\S3.5, 5.2]{FKM}.
They are Hamiltonian unstable by Theorem~\ref{thm:summary}
and satisfy $d_N=D_N=2k=\sqrt{2n+8}-2$.
Thus $d_N$ is unbounded even for fixed $m=3$.

For $(3,20)$ the space $\YY_4$ contributes $25$
dimensions to $E_{48}$ and $d_{48}=D_{48}=8$.
For $(3,24)$ the same base harmonics occur at $48<n=54$,
so $d_{56}=2$ whereas $D_{56}=8$.

\section{A total degree bound}\label{sec:degree}

We prove Theorem~\ref{thm:finite} using the frame $(y,w)$ with
$y\in M_+$ and $w=Py$. The change from $(x,\nu)$ to $(y,w)$ is
orthogonal and constant. It preserves total degree and gives
$\bg=|dy|^2+|dw|^2$. We first split the tangent space of the cover
in these coordinates. Its orthogonal projection controls polynomial
degree, and the same splitting gives the energy of normal extension.
The extension preserves orthogonality to low-degree spherical
harmonics. The sphere spectrum then gives the bound, and a
polynomial divisibility argument excludes equality.

\subsection{The four tangent subspaces}
Let $U$ and $V$ be the matrices whose
columns are $P_i y$ and $P_i w$, respectively. The columns of
$(U,V)$ form an orthonormal system. Indeed,
$\inner{P_i y}{P_j w}=\inner{y}{P_iP_jPy}=0$ since products of
three distinct generators are skew and $q(y)=0$. We have
\[
 Up=w,\qquad Vp=y,\qquad PU=2yp^t-V,\qquad PV=2wp^t-U .
\]
Thus $P$ preserves the orthogonal complement of the columns. Write
$\Pi=\Id-UU^t-VV^t$ for the projection onto this complement.
The two eigenspaces $H_\pm$ of $P$ there
each have dimension $m'$, since $P$ has trace zero both on $\R^N$
and on the span of the columns.

Writing $Q=\sum_i a_iP_i$ for $a\perp p$, the four mutually
orthogonal subspaces of the tangent space are
\[
 \mathcal D_1=\{(Qw,0)\},\qquad
 \mathcal D_2=\{(0,Qy)\},\qquad
 \mathcal D_\pm=\{(Z,\pm Z)/\sqrt2\mid Z\in H_\pm\}.
\]
The first two arise by varying $P$ with $w$ or $y$ fixed, using
$y=Pw$ and $w=Py$. The last two arise by varying $y$ with $P$
fixed, since $H_\pm\subset T_yM_+$. Their dimensions add to $n$.
A deck generator $(y,w)\mapsto(w,-y)$ exchanges $\mathcal D_1$
with $\mathcal D_2$ and $\mathcal D_+$ with $\mathcal D_-$.

For $z=(y,w)$ the matrix of the gradient pairings is the orthogonal
projection onto this tangent space. Summing the four projections gives
\[
 \big(\Gamma(z_i,z_j)\big)_{ij}=
 \begin{pmatrix}
 VV^t-yy^t+\Pi/2 & P\Pi/2\\
 P\Pi/2 & UU^t-ww^t+\Pi/2
 \end{pmatrix}.
\]
Every entry has degree at most two in $(y,w)$, since
\[
 P\Pi=P-2(yw^t+wy^t)+VU^t+UV^t,\qquad p_i=\inner{P_i y}{w}.
\]
Also $\bDelta z=(n/2)z$. In fact $\Delta_+y=(n-m)y$ by minimality
and $\Delta_+w=P\Delta_+y$. Along a great circle of unit speed for $g_\Sigma$
with velocity $Q$, the horizontal lift has
$(\dot y,\dot w)=(Qw,Qy)/2$. Since $\dot Q=-P$ and $Q^2=\Id$,
we get $\ddot z=-z/4$. Thus $D^*Dz=(m/4)z$, proving the assertion
by $\bDelta=\tfrac12\Delta_++2D^*D$.
The chain rule
\[
 \bDelta h(z)=\sum_i(\partial_i h)(z)\bDelta z_i
 -\sum_{i,j}(\partial_i\partial_j h)(z)\Gamma(z_i,z_j)
\]
therefore preserves the degree bound. Since $\bDelta$ commutes
with the deck group, $\Delta$ preserves $\mathcal P_d$ for every $d$.

\subsection{Normal extension}
Tang and Yan \cite[\S2]{TY} used normal extension and cutoffs at the
focal sets to compare a minimal hypersurface with the ambient sphere.
Here the deck symmetry pairs the four contributions to the energy
for the metric $\bg$. We use probability volume measures and write
$\mathcal E$ for the integral of the squared gradient.

Set $c=\cos\theta$, $s=\sin\theta$ and
\[
 \Phi(y,w,\theta)=cy+sw,\qquad 0<\theta<\pi/4 .
\]
This parametrizes $\{-1<F<1\}\subset S^{n+1}$ diffeomorphically.
Indeed $q(\Phi)=p\sin 2\theta$ and $F(\Phi)=\cos4\theta$.
Conversely, for a regular point $v$ set
\[
 p=q(v)/|q(v)|,\qquad \sin2\theta=|q(v)|,\qquad
 y=(c\Id-sP)v/\cos2\theta .
\]
Using $PP_iP=2p_iP-P_i$ gives $|y|=1$ and $q(y)=0$, and then
$v=cy+sPy$. The $\theta$ direction has unit length and is normal
to the slices. On $\mathcal D_1,\mathcal D_2,\mathcal D_+,\mathcal D_-$
the differential has mutually orthogonal images and length factors
\[
 c,\qquad s,\qquad (c+s)/\sqrt2,\qquad (c-s)/\sqrt2 .
\]
The focal sets have measure zero. Multiplying these factors with
their multiplicities gives the spherical measure in
the form $d\mu_{\bg}\,d\beta$, where
\[
 d\beta=b\,\sin^m(2\theta)\cos^{m'}(2\theta)\,d\theta,
 \qquad \int_0^{\pi/4}d\beta=1 .
\]

Suppose $m_*>1$. For a smooth deck-invariant $f$ put
$\widetilde f(\Phi(y,w,\theta))=f(y,w)$. This preserves the
$L^2$ norm and gives $\widetilde f\in H^1(S^{n+1})$. Indeed, at
distance $\rho$ from either endpoint in the $\theta$ variable,
the gradient is $O(\rho^{-1})$ and the density is $O(\rho^j)$
with $j=m$ or $m'$. Cut off to zero on $\rho\le\epsilon$, leaving
the function unchanged on $\rho\ge2\epsilon$, with cutoff derivative
$O(\epsilon^{-1})$. These smooth extensions converge in $L^2$
and their gradients converge in $L^2$ to the regular gradient, since
\[
 \int_0^{2\epsilon}(\rho^{-2}+\epsilon^{-2})\rho^j\,d\rho
 =O(\epsilon^{j-1}).
\]

Let $e_i$ be the integrated squared norm of the component of
$\grad_{\bg}f$ in $\mathcal D_i$. Deck invariance gives
$e_1=e_2$ and $e_+=e_-$. Pairing the reciprocal squared length
factors therefore yields
\[
 \begin{aligned}
 \mathcal E_{S^{n+1}}(\widetilde f)
 &=2\int\left(\frac{e_1+e_2}{\sin^2 2\theta}
                 +\frac{e_++e_-}{\cos^2 2\theta}\right)d\beta\\
 &=n\left(\frac{e_1+e_2}{m-1}+\frac{e_++e_-}{m'-1}\right)
 \le\frac{n}{m_*-1}\mathcal E_{\bg}(f).
 \end{aligned}
\]
Indeed $u=\sin^2 2\theta$ has the beta distribution with parameters
$(m+1)/2,(m'+1)/2$, so the means of $1/u$ and $1/(1-u)$ are
$(m+m')/(m-1)$ and $(m+m')/(m'-1)$.

On the leaf $F=0$ the same pairing compares the normalized
energies for the first fundamental form $I$ and the Gauss metric.
At $\theta=\pi/8$ both denominators in the integrand equal $1/2$.
The volume densities on the leaf differ by a constant factor, so
\begin{equation}\label{eq:energyquarter}
 \mathcal E_{\bg}(f)=\tfrac14\mathcal E_I(f).
\end{equation}
This identity holds for all positive multiplicities and also for
complex functions with $f\circ\tau=\chi f$, $|\chi|=1$, since the
component energies still agree in pairs.

\subsection{The strict bound}
Assume again that $m_*>1$, and let $d$ be a nonnegative even integer.
Since $\Delta$ is self-adjoint with compact resolvent, the orthogonal
complement of the finite-dimensional invariant space $\mathcal P_d$
has an eigenbasis. Take a nonzero real eigenfunction $f$ in this
complement with eigenvalue $\lambda$. For every spherical harmonic
$Y$ of degree at most $d$, the function
\[
 (y,w)\longmapsto\int Y(cy+sw)\,d\beta
\]
is polynomial of total degree at most $d$. Its deck average belongs
to $\mathcal P_d$, so $\widetilde f\perp Y$. Also $\widetilde f$ is
even by the square of the deck generator. The first possible
spherical degree is thus $k=d+2$, giving
\[
 k(k+n)\|f\|_2^2\le\mathcal E_{S^{n+1}}(\widetilde f)
 \le\frac{n}{m_*-1}\lambda\|f\|_2^2 .
\]
Equality on the left would make $\widetilde f$ the restriction of a
homogeneous harmonic polynomial $Y$ of degree $k$, pointwise on the
regular set by continuity. Its spherical gradient would be orthogonal
to that of $F$, since $\widetilde f$ is constant along the normal
arcs. Removing the radial components and using homogeneity gives
the polynomial identity
\[
 |v|^2\inner{\nabla F(v)}{\nabla Y(v)}=4kF(v)Y(v).
\]
The prime polynomial $|v|^2$ cannot divide the nonzero harmonic
polynomial $Y$ by harmonic decomposition. Nor can it divide $F$.
Indeed, after complexification with the bilinear inner product,
$v=y+\mathrm i w$ satisfies $v^tv=0$ and $q(v)=2\mathrm i p$,
so $F(v)=8$. This contradiction proves $\lambda>C_d$ and
completes the proof of Theorem~\ref{thm:finite}.

\appendix

\section{Clifford coordinates in dimension thirty}\label{app:examples}

We consider three sets of coordinates on the cover. For each
set we compute the spectrum on the closed subspace of $L^2(L)$
spanned by deck-invariant polynomials in these coordinates. The pair $(q,r)$ applies to $(7,8)$ and indefinite
$(8,7)$, and the pair $(\sigma,r)$ to indefinite $(8,7)$ alone.
Both constructions yield rotation potentials at eigenvalue $30$.
For definite $(8,7)$ we use a function $\rho$ of the Gram determinant.
The first positive eigenvalue on the closed subspace generated by
polynomials in $\rho$ is $36$. Thus this subspace contains no
nonzero eigenfunctions at $30$ or $32$.

\subsection{Two types of quadratic coordinates}
Let $Q$ be a symmetric involution anticommuting with the $P_i$.
For $(7,8)$ take $Q=P_0\cdots P_7$. For indefinite $(8,7)$ take
$Q(a,b)=(b,a)$ in \eqref{eq:block}. For definite
$(8,7)$ such a $Q$ would anticommute with $P_0\cdots P_8=\pm\Id$.
We also consider a symmetric involution $S$ commuting with all $P_i$
and satisfying $S[y]=0$ on $M_+$. In focal coordinates,
\[
 r=Q[x]=Q[y]/\sqrt2,\qquad
 \sigma=S[x]=(SP)[y]/\sqrt2 .
\]
Indeed $Q[Py]=-Q[y]$ and $S[Py]=S[y]$. Both functions change sign
under $(y,P)\mapsto(Py,-P)$.

For the extended Clifford system $(P_0,\ldots,P_m,Q)$, the
function $Q[y]=\sqrt2\,r$ on $M_+$ is the isoparametric function
$f_m$ of Qian and Tang \cite[Lemma~2.1 of the arXiv version]{QT}.
They compute its squared gradient and Laplacian for the metric
induced by the unit sphere, using $-\Delta_+$ as their Laplacian.

Write $\phi_U=U[y]/\sqrt2$ for $U=Q$ or $SP$ and put
$b=m'$ or $m'+1$, respectively. Then
\begin{equation}\label{eq:examples-grad}
 D\phi_U=0,\qquad \bDelta\phi_U=2b\phi_U,\qquad
 \Gamma(\phi_U,\phi_V)=\inner{Uy}{Vy}-2\phi_U\phi_V .
\end{equation}
In fact, $\partial_H U=[HP/2,U]$ for $H$ tangent to the Clifford
sphere at $P$, proving the first identity. Both matrices are traceless, and
$\sum_i P_iUP_i$ equals $-(m+1)U$ for $Q$ and $(1-m)U$ for $SP$.
Thus \eqref{eq:vertical} gives $\Delta_+\phi_U=4b\phi_U$.
Also $Uy$ is orthogonal to every $P_i y$, since for $SP$ the
pairing is $p_iS[y]$. For the metric on $M_+$ induced by the unit
sphere, we therefore have $\grad_+\phi_U=\sqrt2(Uy-U[y]y)$.
Since the metric on each lifted fiber is twice this metric and
$D\phi_U=D\phi_V=0$, the last identity in \eqref{eq:examples-grad}
follows for any two such matrices.

In particular $\bDelta$ acts on functions of $t=\phi_U$ by
\[
 \mathscr D_b=-(1-2t^2)\frac{d^2}{dt^2}+2bt\frac{d}{dt}.
\]
On polynomials this operator is triangular, with distinct diagonal
entries $2k(k+b-1)$ for $k\ge0$. Denote its monic Gegenbauer
eigenpolynomial of degree $k$ by $G_{k,b}$. It has parity $(-1)^k$.
The range of $\phi_U$ is $I=[-1/\sqrt2,1/\sqrt2]$, since it has
mean zero, cannot vanish identically and has critical values only
at the endpoints by \eqref{eq:examples-grad}.

\subsection{The base sphere and the extra generator}
Assume that the extra generator $Q$ exists.
The pair $(q,r)$ ranges over $S^m(1/\sqrt2)\times I$ since
$q=p/\sqrt2$ and $r$ depends only on $y$. As $Dr=0$, the two
factors have orthogonal gradients. For a degree $d$ spherical
harmonic $Y_d$ on the base sphere the products
$Y_d(q)G_{k,m'}(r)$ descend for $d+k$ even and give the spectrum
\[
 2d(d+m-1)+2k(k+m'-1),\qquad d,k\ge0,\quad d+k\ \text{even}.
\]
The pairs $(2,0)$ and $(0,2)$ give $4(m+1)$ and $4(m'+1)$,
namely $32$ and $36$ in some order. The first positive value is
$30$ at $(1,1)$, with rotation potentials
\[
 h_{-P_iQ/2}=\tfrac12\inner{P_iQy}{Py}
 =\tfrac12p_iQ[y]=q_i r .
\]

\subsection{The volume element and the Gram determinant}
For $(8,7)$ use \eqref{eq:block} and put $S=\operatorname{diag}(\Id,-\Id)$.
As shown just before \eqref{eq:spinpair}, $|a|^2=|b|^2=1/2$
on $M_+$, so $S[y]=0$.

In the indefinite model $S$ is the Clifford volume element up to sign.
Since $S[y]=0$ on $M_+$, $Sy$ is a unit normal in the sphere.
Write $Sy=P_e y$ with $P_e=\sum e_iP_i$ and $|e|=1$. Then
$\sqrt2\sigma=p\cdot e$. As $Q$ commutes with $PP_e$,
symmetrization gives
\[
 \inner{SPy}{Qy}=\inner{PP_e y}{Qy}=(p\cdot e)Q[y]=2\sigma r .
\]
Consequently $\Gamma(\sigma,r)=0$ and $h_{-SQ/2}=\sigma r$.
For each fixed $y$, varying $p$ fills $I$ in the first coordinate,
so $(\sigma,r)$ ranges over $I^2$. The products
$G_{j,8}(\sigma)G_{k,7}(r)$ with $j+k$ even give the spectrum
\[
 2j(j+7)+2k(k+6),\qquad j,k\ge0,\quad j+k\ \text{even},
\]
again starting at $30$ above the constants.

In the definite model let $S_1=S$ and let $S_2$ interchange the
two blocks. An orthogonal change of the two copies takes $S_1$
to $S_2$ and preserves $M_+$, so $S_2[y]=0$ as well. Since
$S_1,S_2$ anticommute, $\sigma_\alpha=S_\alpha[x]$ satisfy
\[
 \bDelta\sigma_\alpha=16\sigma_\alpha,\qquad
 \Gamma(\sigma_\alpha,\sigma_\beta)
 =\delta_{\alpha\beta}-2\sigma_\alpha\sigma_\beta .
\]
For $x=(u,v)$ the function
\[
 \rho=\sigma_1^2+\sigma_2^2
 =1-4\bigl(|u|^2|v|^2-\inner{u}{v}^2\bigr)
\]
descends and is invariant under $\Spin(9)\times O(2)$. We obtain
\[
 \bDelta\rho=36\rho-4,\qquad
 \Gamma(\rho,\rho)=4\rho-8\rho^2 .
\]
The two identities exclude a constant solution. The operator on
functions of $\rho$ is $-(4\rho-8\rho^2)d^2/d\rho^2+(36\rho-4)d/d\rho$.
Its Jacobi eigenpolynomials of degree $k$ give $4k(2k+7)$ for
$k\ge0$, with first nonconstant eigenfunction $\rho-1/9$.

In each calculation the eigenpolynomials span the indicated
polynomials by degree, using spherical harmonic decomposition in
the $q$ variable and deck averaging for descent. Their span is
therefore dense in the corresponding closed subspace.

\section*{Use of artificial intelligence}
ChatGPT and OpenAI Codex assisted with mathematical exploration,
drafting, and proof checking. The authors take full responsibility for the content of the paper.

\end{document}